\documentclass[12pt,letterpaper,reqno]{amsart}

\usepackage[T1]{fontenc}

\usepackage{amsmath}
\usepackage{amssymb}
\usepackage{amsfonts}
\usepackage{amsthm}

\usepackage{enumitem}
\usepackage{booktabs}

\usepackage{graphicx}
\usepackage{float}
\usepackage{tikz}
\usepackage{pgfplots}
\pgfplotsset{compat=1.18}
\usetikzlibrary{positioning,shapes.geometric,arrows.meta}

\usepackage{xcolor}
\definecolor{darkgreen}{HTML}{006400}
\usepackage[
colorlinks=true,
linkcolor=blue,
citecolor=green,
urlcolor=magenta,
pdfstartview=FitH
]{hyperref}
\usepackage{doi}

\newtheoremstyle{plainnobrackets}
  {\topsep}{\topsep}{\itshape}{} {\bfseries}{.}{0.5em}
  {\thmname{#1}\thmnumber{ #2}\thmnote{ #3}}
\newtheoremstyle{definitionnobrackets}
  {\topsep}{\topsep}{\normalfont}{} {\bfseries}{.}{0.5em}
  {\thmname{#1}\thmnumber{ #2}\thmnote{ #3}}
\newtheoremstyle{remarknobrackets}
  {\topsep}{\topsep}{\normalfont}{} {\itshape}{.}{0.5em}
  {\thmname{#1}\thmnumber{ #2}\thmnote{ #3}}

\theoremstyle{plainnobrackets}
\newtheorem{thm}{Theorem}[section]
\newtheorem{lemma}[thm]{Lemma}
\newtheorem{prop}[thm]{Proposition}
\newtheorem{cor}[thm]{Corollary}

\newtheorem{ques}[thm]{Question}
\newtheorem{conj}[thm]{Conjecture}

\theoremstyle{definitionnobrackets}

\newtheorem{defin}[thm]{Definition}

\theoremstyle{remarknobrackets}
\newtheorem{rem}[thm]{Remark}

\numberwithin{equation}{section}

\newcommand{\bC}{\mathbb{C}}

\newcommand{\bM}{\mathbb{M}}
\newcommand{\bP}{\mathbb{P}}

\newcommand{\bR}{\mathbb{R}}

\newcommand{\diag}{\operatorname{diag}}
\newcommand{\sym}{\mathrm{sym}}
\newcommand{\qsym}{\mathrm{qsym}}
\newcommand{\trS}{\mathcal{S}}

\DeclareMathOperator{\Tr}{Tr}
\DeclareMathOperator{\Ree}{Re}
\DeclareMathOperator{\Imm}{Im}

\DeclareMathOperator{\rank}{rank}

\begin{document}

\baselineskip=15pt

\title[Quadratic symmetric modulus and positive linear maps]{Inequalities for the quadratic symmetric modulus and positive linear maps}

\author{Mohamed Amine Aouichaoui}
\address{Department of Mathematics, Faculty of Sciences of Monastir, University of Monastir, 5019 Monastir, Tunisia}
\email{aouichaoui.mohamedamine@fsm.u-monastir.tn, amine.aouichaoui@fsm.rnu.tn}

\author[J.-C.~Bourin]{Jean-Christophe Bourin}
\address{Universit\'e Marie et Louis Pasteur, CNRS, LmB (UMR 6623), F-25000 Besan\c{c}on, France}
\email{jcbourin@univ-fcomte.fr}

\maketitle

\vskip 10pt\noindent
{\small
{\bf Abstract.} We prove a triangle inequality for the quadratic symmetric modulus of a sum of $m$ matrices:
$$
\left\| \left|\sum_{k=1}^m A_k\right|_{\qsym}\right\| \le 2^{1/4}  \left\| \sum_{k=1}^m |A_k|_{\qsym}\right\|
$$
for every symmetric (i.e., unitarily invariant) norm, where $|A|_{\qsym}=\sqrt{(|A|^2+|A^*|^2)/2}$. For the operator norm and in dimension $d\ge 4$, the constant $2^{1/4}$ is optimal. For the Schatten $p$-norms, this considerably improves a result of T.~Zhang, whose constant blows up as the dimension grows. Along the way, we obtain some results on positive linear maps which are crucial for our proofs and may be of independent interest. The extension to operators on a Hilbert space of arbitrary dimension requires a somewhat different approach from the matrix case.

\vskip 5pt\noindent
{\it Keywords.} Operator symmetric moduli, matrix inequalities, positive linear maps, Ky Fan norms, operators on Hilbert spaces.

\vskip 5pt\noindent
{\it 2020 Mathematics Subject Classification.} 15A42, 15A60, 47A30, 47A60.
}

\section{Introduction}

\noindent
In \cite{BLparall}, the second author and Lee initiated the study of symmetric moduli of matrices. This paper adds a few theorems to this line of research. For $Z\in\bM_d$, the space of complex $d\times d$ matrices, the symmetric modulus and the quadratic symmetric modulus are defined, respectively, as
$$
|Z|_{\sym}= \frac{|Z|+|Z^*|}{2}, \qquad
|Z|_{\qsym}=\sqrt{\frac{|Z|^2+|Z^*|^2}{2}}.
$$
Note that
$$
|Z|_{\qsym}=\sqrt{|{\mathrm{Re\,}}Z|^2+ |{\mathrm{Im\,}}Z|^2}.
$$
Among the first results of the theory, both dating from February 2026, are two triangle inequalities of a rather different nature. The first one is a norm inequality due to Bourin and Lee \cite{BLpams}.

\vskip 5pt
\begin{thm}\label{BLsym}   Let $\{X_k\}_{k=1}^m$ be in $\bM_d$. Then, for every symmetric norm $\|\cdot\|$,
$$
\left\|\left|\sum_{k=1}^m X_k\right|_{\sym} \right\|\le \sqrt{2} \left\|\sum_{k=1}^m \left|X_k\right|_{\sym}\right\|.
$$
\end{thm}

\vskip 5pt
For $d\ge 3$, the constant $\sqrt{2}$ is optimal for the operator norm, as shown by a simple example due to Zhang \cite{Zhangjlms}. The second one is a striking theorem of Zhang \cite{Zhangtriang}.

\vskip 5pt\noindent
\begin{thm}\label{thZ}  Let $A,B\in\bM_d$. Then there exist unitaries $U,V\in\bM_d$ such that
$$
|A+B|_{\qsym} \le U|A|_{\qsym}U^* +V|B|_{\qsym}V^*.
$$
\end{thm}

\vskip 5pt
Consequently, for every symmetric norm $\|\cdot\|$ on $\bM_d$, the map $X\mapsto \| |X|_{\qsym}\|$ is a weakly unitarily invariant norm. However, this unitary orbit inequality does not yield a triangle inequality as strong as Theorem~\ref{BLsym}, with the sum inside the norm on the right-hand side, except, of course, for the trace norm $\|\cdot\|_1$. Indeed, taking traces in Zhang's theorem, we immediately obtain:

\vskip 5pt
\begin{cor}\label{cor1}   Let $\{X_k\}_{k=1}^m$ be in $\bM_d$. Then
$$
\left\|\left|\sum_{k=1}^m X_k\right|_{\qsym} \right\|_1\le  \left\|\sum_{k=1}^m \left|X_k\right|_{\qsym}\right\|_1.
$$
\end{cor}

\vskip 5pt
The proof of Theorem~\ref{thZ} is short but ingenious; see also \cite{survey} for another proof. Corollary~\ref{cor1} can also be obtained by a simple dilation argument \cite[Theorem~8.3]{Zhangjlms}: with $\Phi(X)=2^{-1/2}\begin{pmatrix} X&0\\ X^*&0\end{pmatrix}$, one has $|\Phi(X)|=|X|_{\qsym}\oplus 0$, and the corollary follows from the triangle inequality for the trace norm applied to the matrices $\Phi(X_k)$.

For the Schatten $p$-norms with $p>1$, Zhang obtained in \cite[Theorem~8.3]{Zhangjlms} estimates of the form
$$
\left \| \left|\sum_{k=1}^m X_k\right|_{\qsym} \right\|_p \le c_p(m,d) \left\|\sum_{k=1}^m \left|X_k\right|_{\qsym}\right\|_p,
$$
with $c_p(m,d)=(\min\{m,2d\})^{\frac{1}{2}-\frac{1}{2p}}$, a constant which blows up as $m,d\to\infty$. In Section~\ref{sec:sym} we show that one can actually take $c_p(m,d)\le 2^{1/4}$, and that the constant $2^{1/4}$ is optimal for the operator norm. This answers Problem~6.14 in the survey of Bourin and Zhang \cite{survey} by giving a dimension-free bound. Section~\ref{sec:plm} is devoted to some lemmas on positive linear maps, of independent interest, which are needed in Section~\ref{sec:sym}. We begin in Section~\ref{sec:HS} with the case $p=2$, that is, the Hilbert--Schmidt norm. Finally, Section~\ref{sec:inf} deals with operators on a Hilbert space of arbitrary dimension: we obtain the operator norm inequality and the Ky Fan norm inequalities, hence the estimates for all fully symmetric norms and for the essential norm. This requires proofs which differ from those that first come to mind in finite dimension. Throughout the paper, we have chosen to present several proofs whenever possible, as they shed light on different aspects of the results.

\section{A triangle inequality for the Hilbert--Schmidt norm}\label{sec:HS}

For the trace norm, the constant $\sqrt{2}$ in Theorem~\ref{BLsym} can obviously be replaced by $1$, since $\||Z|_{\sym}\|_1=\|Z\|_1$. For the quadratic symmetric modulus, the same phenomenon occurs with the Hilbert--Schmidt norm. The following theorem is equivalent to a theorem of Zhang, as pointed out in Remark~\ref{remZhang}.

\vskip 5pt
\begin{thm}\label{thmHS}   Let $\{X_k\}_{k=1}^m$ be in $\bM_d$. Then
$$
\left\|\left|\sum_{k=1}^m X_k\right|_{\qsym} \right\|_2\le  \left\|\sum_{k=1}^m \left|X_k\right|_{\qsym}\right\|_2.
$$
\end{thm}

\vskip 5pt
The proof relies on two lemmas. The first one is a Cauchy--Schwarz type inequality \cite[Lemma~7.2]{Zhangjlms}; we recall its short proof.

\vskip 5pt
\begin{lemma}\label{lemCS} Let $X,Y\in\bM_d$. Then
$$
\left|\Tr XY \right|\le \left(\Tr |X||Y^*|\right)^{1/2} \left(\Tr |X^*||Y| \right)^{1/2}.
$$
\end{lemma}

\begin{proof}
Write $X=|X^*|U^*$ and $Y=V|Y|$ with $U,V$ unitary, so that $|X|=U|X^*|U^*$ and $|Y^*|=V|Y|V^*$. By the Cauchy--Schwarz inequality for the Hilbert--Schmidt inner product,
\begin{align*}
\left|\Tr XY\right| &= \left|\Tr \left(|Y|^{1/2}|X^*|^{1/2}\right)\left(|X^*|^{1/2}U^*V|Y|^{1/2}\right)\right| \\
&\le \left\| |X^*|^{1/2}|Y|^{1/2}\right\|_2 \left\| U|X^*|^{1/2}U^*\, V|Y|^{1/2}V^*\right\|_2 \\
&= \left(\Tr |X^*||Y|\right)^{1/2}\left(\Tr |X||Y^*|\right)^{1/2}. \qedhere
\end{align*}
\end{proof}

\vskip 5pt
\begin{rem}\label{remCS} Lemma~\ref{lemCS} is already implicit in \cite{Bourin2006}, where it is used to give a proof of von Neumann's trace inequality. It also appears in \cite{LinZhang}, where it is a key step in the proof of Lee's conjecture.
\end{rem}

\vskip 5pt
The second one is a special case of Lieb's concavity theorem \cite[Theorem~1]{Lieb}, which asserts that the map $(X,Y)\mapsto \Tr X^{1/2}Y^{1/2}$ is jointly concave on pairs of positive semidefinite matrices; see also \cite[Lemma~7.3]{Zhangjlms}.

\vskip 5pt
\begin{lemma}\label{lemLieb} Let $X_1,X_2,Y_1,Y_2\in\bM_d$ be positive semidefinite. Then
$$
\Tr \left(\frac{X_1+X_2}{2}\right)^{1/2}\left(\frac{Y_1+Y_2}{2}\right)^{1/2} \ge \frac{\Tr X_1^{1/2}Y_1^{1/2} + \Tr X_2^{1/2}Y_2^{1/2}}{2}.
$$
\end{lemma}

\vskip 5pt
\begin{rem}\label{remAndo} There is a very transparent proof of Lemma~\ref{lemLieb}, due to Ando \cite{Ando}; see also \cite[Theorem~4.3.3]{Bhatia}. Here $\#$ denotes the geometric mean of positive operators, defined in any dimension, without invertibility assumption: see Ando's lecture notes \cite{Ando78}, Kubo and Ando \cite{KA} and, in the framework of positive sesquilinear forms, Pusz and Woronowicz \cite{PW}. Endow $\bM_d$ with the Hilbert--Schmidt inner product $\langle X,Y\rangle=\Tr X^*Y$, and for $C,D\in\bM_d$ denote by $CxD$ the operator $X\mapsto CXD$ on $\bM_d$; in particular, $Ax$ and $xB$ stand for the left and right multiplications $X\mapsto AX$ and $X\mapsto XB$. If $A,B\ge 0$, then $Ax$ and $xB$ are commuting positive operators, hence their geometric mean is
$$
Ax\# xB=A^{1/2}xB^{1/2}.
$$
By the joint concavity and the positive homogeneity of the geometric mean,
$$
(A_1x+A_2x)\#(xB_1+xB_2)\ge A_1x\# xB_1+A_2x\# xB_2,
$$
that is, $(A_1+A_2)^{1/2}x(B_1+B_2)^{1/2}\ge A_1^{1/2}xB_1^{1/2}+A_2^{1/2}xB_2^{1/2}$. Evaluating the corresponding quadratic forms at $X=I$, we get
$$
\Tr (A_1+A_2)^{1/2}(B_1+B_2)^{1/2}\ge \Tr A_1^{1/2}B_1^{1/2}+\Tr A_2^{1/2}B_2^{1/2},
$$
which is Lemma~\ref{lemLieb} with $X_i=A_i$ and $Y_i=B_i$, up to a factor $2$.
\end{rem}

\vskip 5pt
\begin{proof}[Proof of Theorem~\ref{thmHS}]
Note that $\||Z|_{\qsym}\|_2=\|Z\|_2$ for every $Z\in\bM_d$. Expanding the squares of both sides of the inequality, we see that it suffices to show that
\begin{equation}\label{eq:keyHS}
\Ree \Tr A^*B \le \Tr |A|_{\qsym}|B|_{\qsym}
\end{equation}
for all $A,B\in\bM_d$. By Lemma~\ref{lemCS} applied to $X=A^*$ and $Y=B$, and by the arithmetic-geometric mean inequality,
$$
\left|\Tr A^*B\right| \le \left(\Tr |A^*||B^*|\right)^{1/2}\left(\Tr |A||B|\right)^{1/2} \le \frac{\Tr |A||B| + \Tr|A^*||B^*|}{2}.
$$
Applying Lemma~\ref{lemLieb} with $X_1=|A|^2$, $X_2=|A^*|^2$, $Y_1=|B|^2$ and $Y_2=|B^*|^2$, we obtain
$$
\frac{\Tr |A||B| + \Tr|A^*||B^*|}{2} \le \Tr \left(\frac{|A|^2+|A^*|^2}{2}\right)^{1/2}\left(\frac{|B|^2+|B^*|^2}{2}\right)^{1/2} = \Tr |A|_{\qsym}|B|_{\qsym},
$$
which proves \eqref{eq:keyHS}.
\end{proof}

\vskip 5pt
\begin{rem}\label{remZhang} Since $\||Z|_{\qsym}\|_2=\|Z\|_2$, Theorem~\ref{thmHS} is equivalent to the inequality
$\|\sum_{k=1}^m X_k\|_2\le \|\sum_{k=1}^m |X_k|_{\qsym}\|_2$ of \cite[Theorem~7.4]{Zhangjlms}, and \eqref{eq:keyHS} is \cite[Remark~7.5]{Zhangjlms}. In particular, the constant $\sqrt{(1+\sqrt{\min\{m,2d\}})/2}$ given for $p=2$ in \cite[Theorem~8.3]{Zhangjlms} can be replaced by $1$.
\end{rem}

\vskip 5pt
We now turn to operators on a Hilbert space $\mathcal{H}$ of arbitrary dimension. For $X\in B(\mathcal{H})$ and $p\ge 1$, we set $\|X\|_p=\infty$ if $X$ does not belong to the Schatten class $\trS_p$.

\vskip 5pt
\begin{thm}\label{thmBH} Let $\{X_k\}_{k=1}^m$ be in $B(\mathcal{H})$ and let $p\in\{1,2\}$. Then
$$
\left\|\left|\sum_{k=1}^m X_k\right|_{\qsym} \right\|_p\le  \left\|\sum_{k=1}^m \left|X_k\right|_{\qsym}\right\|_p.
$$
\end{thm}

\vskip 5pt
\begin{proof}
We may assume that the right-hand side is finite. Since $0\le |X_k|_{\qsym}$ and $|X_k|_{\qsym}\le \sum_{j=1}^m |X_j|_{\qsym}$, each $|X_k|_{\qsym}$ then belongs to $\trS_p$. Moreover $|X_k|^2\le 2|X_k|_{\qsym}^2$, hence $|X_k|\le \sqrt{2}\,|X_k|_{\qsym}$ by operator monotonicity of $t\mapsto\sqrt{t}$, so that $X_k\in\trS_p$ for all $k$.

\vskip 5pt
{\it The case $p=1$.} The dilation argument given after Corollary~\ref{cor1} works verbatim: with $\Phi(X)=2^{-1/2}\begin{pmatrix} X&0\\ X^*&0\end{pmatrix}\in B(\mathcal{H}\oplus\mathcal{H})$, we have $|\Phi(X)|=|X|_{\qsym}\oplus 0$ for every $X\in B(\mathcal{H})$, hence
$$
\left\|\left|\sum_{k=1}^m X_k\right|_{\qsym} \right\|_1 = \left\|\sum_{k=1}^m \Phi(X_k)\right\|_1 \le \sum_{k=1}^m \|\Phi(X_k)\|_1 = \sum_{k=1}^m \Tr |X_k|_{\qsym}=\left\|\sum_{k=1}^m \left|X_k\right|_{\qsym}\right\|_1.
$$

\vskip 5pt
{\it The case $p=2$.} We give two proofs. Both reduce the statement to Theorem~\ref{thmHS}; the first one relies on a norm continuity property of the square root, the second one only on strong convergence.

\vskip 5pt
{\it First proof.} Assume first that the operators $X_k$ have finite rank, and let $E$ be the finite dimensional subspace spanned by the ranges of the $X_k$ and of the $X_k^*$. With respect to the decomposition $\mathcal{H}=E\oplus E^{\perp}$, we have $X_k=Y_k\oplus 0$ with $Y_k\in B(E)$, so that $|X_k|_{\qsym}=|Y_k|_{\qsym}\oplus 0$ and $|\sum_k X_k|_{\qsym}=|\sum_k Y_k|_{\qsym}\oplus 0$. Hence the inequality follows from Theorem~\ref{thmHS}. In the general case, we approximate each $X_k$ in the Hilbert--Schmidt norm by finite rank operators. It then suffices to know that the map $X\mapsto |X|_{\qsym}$ is continuous on $\trS_2$ for the Hilbert--Schmidt norm. This follows from two facts: the map $X\mapsto (X^*X+XX^*)/2$ is continuous from $\trS_2$ into $\trS_1$, and the Powers--St{\o}rmer inequality \cite{PS}
$$
\left\| A^{1/2}-B^{1/2}\right\|_2^2\le \|A-B\|_1, \qquad A,B\in\trS_1,\ A,B\ge 0,
$$
shows that $A\mapsto A^{1/2}$ is continuous from the positive part of $\trS_1$ into $\trS_2$.

\vskip 5pt
{\it Second proof.} Recall that the operators $X_k$ belong to $\trS_2$ so that their ranges and those of the $X_k^*$ are separable. The closed subspace $\mathcal{H}_0$ spanned by these ranges is separable. Hence we may assume that $\mathcal{H}=\mathcal{H}_0$ is separable. Let $(P_n)$ be an increasing sequence of finite rank projections converging strongly to the identity, and set $X_{k,n}=P_nX_kP_n$. Since the operators $X_{k,n}$ act on the finite dimensional space $P_n\mathcal{H}$, Theorem~\ref{thmHS} yields
$$
\left\|\left|\sum_{k=1}^m X_{k,n}\right|_{\qsym} \right\|_2\le  \left\|\sum_{k=1}^m \left|X_{k,n}\right|_{\qsym}\right\|_2.
$$
As $n\to\infty$, $X_{k,n}\to X_k$ in the Hilbert--Schmidt norm. Hence the left-hand side, which is equal to $\|\sum_k X_{k,n}\|_2$, tends to $\|\sum_k X_k\|_2=\||\sum_k X_k|_{\qsym}\|_2$. It remains to check that $|X_{k,n}|_{\qsym}\to |X_k|_{\qsym}$ in the Hilbert--Schmidt norm. Since $X_{k,n}\to X_k$ and $X_{k,n}^*\to X_k^*$ strongly, with $\|X_{k,n}\|_\infty\le\|X_k\|_\infty$, and since multiplication is jointly strongly continuous on bounded sets, we have $|X_{k,n}|_{\qsym}^2\to |X_k|_{\qsym}^2$ strongly. As $t\mapsto\sqrt{t}$ is a uniform limit of polynomials on bounded intervals, it follows that $|X_{k,n}|_{\qsym}\to |X_k|_{\qsym}$ strongly. Hence, for every rank one operator $R=|a\rangle\langle b|$ with $a,b\in\mathcal{H}$,
$$
\Tr |X_{k,n}|_{\qsym}R=\langle b,|X_{k,n}|_{\qsym}a\rangle \longrightarrow \langle b,|X_{k}|_{\qsym}a\rangle=\Tr |X_{k}|_{\qsym}R,
$$
and by linearity the same holds for every finite rank operator $R$. Since the finite rank operators are dense in the Hilbert space $\trS_2$, endowed with the inner product $\langle X,Y\rangle=\Tr X^*Y$, and since the norms $\||X_{k,n}|_{\qsym}\|_2=\|X_{k,n}\|_2\le\|X_k\|_2$ are bounded, it follows that $|X_{k,n}|_{\qsym}\to |X_k|_{\qsym}$ weakly in $\trS_2$. Since moreover
$$
\left\||X_{k,n}|_{\qsym}\right\|_2=\|X_{k,n}\|_2\to\|X_k\|_2=\left\||X_k|_{\qsym}\right\|_2,
$$
the convergence holds in norm.
\end{proof}

\vskip 5pt
Since the constant is $1$ both for the trace norm (Corollary~\ref{cor1}) and for the Hilbert--Schmidt norm (Theorem~\ref{thmHS}), it is natural to expect that the same holds for all Schatten $p$-norms with $1\le p\le 2$. Extensive numerical tests in dimension $4$, with $m=2,3,4$ matrices, support this.

\vskip 5pt
\begin{conj}\label{conjp} Let $1\le p\le 2$ and let $\{X_k\}_{k=1}^m$ be in $\bM_d$. Then
$$
\left\|\left|\sum_{k=1}^m X_k\right|_{\qsym} \right\|_p\le  \left\|\sum_{k=1}^m \left|X_k\right|_{\qsym}\right\|_p.
$$
\end{conj}

\vskip 5pt
This cannot be derived from the cases $p=1$ and $p=2$ by interpolation, since $X\mapsto |X|_{\qsym}$ is not linear. For $p>2$ the constant $1$ is no longer valid: numerically, for $p=3$, the best constant is greater than $1.006$, already for two matrices in $\bM_4$.

\section{Block matrices and positive linear maps}\label{sec:plm}

Our aim is to compare $|A+B|_{\qsym}$ with $|A|_{\qsym}+|B|_{\qsym}$. We work with two matrices $A,B\in\bM_d$; the case of $m$ matrices is similar (see Remark~\ref{remmulti}). For convenience, in this section we write
$$
A=h(A)+ik(A)
$$
for the Cartesian decomposition of $A$, where $h(A)=\Ree A$ and $k(A)=\Imm A$ are Hermitian, and $q(A)=|A|_{\qsym}$, so that $q^2(A)=h^2(A)+k^2(A)$. For a positive semidefinite matrix $X$ and $s>0$, $X^{-s}$ denotes the generalized inverse of $X^s$, that is, the inverse of $X^s$ on its range, extended by $0$ on its kernel. Since $h^2(A)\le q^2(A)$ and $k^2(A)\le q^2(A)$, the kernel of $q(A)$ is contained in the kernels of $h(A)$ and $k(A)$; hence $h(A)$ and $k(A)$ commute with the support projection of $q(A)$ and vanish on its kernel. This will be used freely below.

To compare $q(A+B)$ with $q(A)+q(B)$, we use a standard block matrix technique. For $X\in\bM_d$ and $Y\in\bM_{2d}$, we write $X\simeq_0 Y$ when $Y$ is unitarily equivalent to $X\oplus 0_d$. With $V^*=\begin{bmatrix} q^{1/2}(A) & q^{1/2}(B)\end{bmatrix}$, we have
$$
q(A)+q(B)=V^*V \simeq_0 VV^*=\begin{bmatrix} q(A) &q^{1/2}(A)q^{1/2}(B) \\ q^{1/2}(B)q^{1/2}(A) & q(B) \end{bmatrix}.
$$
On the other hand, $q(A+B)=\sqrt{h^2(A+B)+k^2(A+B)}$ with
$$
h^2(A+B)=h^2(A)+h^2(B)+h(A)h(B)+h(B)h(A),
$$
and similarly for $k^2(A+B)$. Keeping in mind that we wish to compare $q(A+B)$ with $q(A)+q(B)\simeq_0 VV^*$, we note that the terms of $h^2(A+B)$ can be recovered from $VV^*$ by a simple congruence. Indeed, let
$$
H= \begin{bmatrix} q^{-1/2}(A) h(A)q^{-1/2}(A) &0 \\ 0&q^{-1/2}(B)h(B)q^{-1/2}(B)  \end{bmatrix}.
$$
Then
$$
HVV^*H=\begin{bmatrix}  q^{-1/2}(A)h^2(A) q^{-1/2}(A) & q^{-1/2}(A) h(A)h(B) q^{-1/2}(B)
 \\  q^{-1/2}(B) h(B)h(A) q^{-1/2}(A)  & q^{-1/2}(B)h^2(B)q^{-1/2}(B) \end{bmatrix},
$$
hence
$$
V^*HVV^*HV=h^2(A)+h^2(B) +h(A)h(B) + h(B)h(A)=h^2(A+B).
$$
Similarly, with
$$
K= \begin{bmatrix} q^{-1/2}(A) k(A)q^{-1/2}(A) &0 \\ 0&q^{-1/2}(B)k(B)q^{-1/2}(B)  \end{bmatrix},
$$
we have
$$
KVV^*K=\begin{bmatrix} q^{-1/2}(A) k^2(A) q^{-1/2}(A) & q^{-1/2}(A)k(A)k(B) q^{-1/2}(B) \\ q^{-1/2}(B)k(B)k(A) q^{-1/2}(A) &  q^{-1/2}(B)k^2(B)q^{-1/2}(B) \end{bmatrix},
$$
so that
$$
V^*KVV^*KV=k^2(A)+k^2(B) +k(A)k(B) + k(B)k(A)=k^2(A+B).
$$
Finally, $q^{-1/2}(A)\left(h^2(A)+k^2(A)\right)q^{-1/2}(A)=q(A)$, and similarly for $B$. We have thus proved:

\vskip 5pt
\begin{lemma}\label{lemblock} Let $A,B\in\bM_d$. Let $V^*=\begin{bmatrix} q^{1/2}(A) & q^{1/2}(B)\end{bmatrix}$,
\begin{align*}
H&=q^{-1/2}(A)h(A)q^{-1/2}(A)\oplus q^{-1/2}(B)h(B)q^{-1/2}(B), \\
K&=q^{-1/2}(A)k(A)q^{-1/2}(A)\oplus q^{-1/2}(B)k(B)q^{-1/2}(B),
\end{align*}
and let $\Psi:\bM_{2d}\to\bM_{2d}$ be the positive linear map
$$
\Psi(X)=HXH+KXK.
$$
Then
$$
q^2(A+B)= V^*\,\Psi(VV^*)\,V \qquad\text{and}\qquad \Psi(Z)=Z, \quad\text{where } Z=q(A)\oplus q(B).
$$
\end{lemma}

\vskip 5pt
\begin{rem}\label{remmulti} For $m$ matrices $A_1,\ldots,A_m$, the same computation holds with $V^*=\begin{bmatrix} q^{1/2}(A_1) & \cdots & q^{1/2}(A_m)\end{bmatrix}$, and with $H$ and $K$ block diagonal with $m$ diagonal blocks. The map $\Psi$ still has two terms. This is the reason why the constants obtained in Section~\ref{sec:sym} do not depend on $m$.
\end{rem}

\vskip 5pt
The map $\Psi$ in Lemma~\ref{lemblock} leaves the positive matrix $Z$ invariant. This leads to the following definition. For a positive linear map $\Phi:\bM_d\to\bM_d$, let $\bP_{\Phi}$ denote the set of positive semidefinite matrices $Z\in\bM_d$ such that $Z\ge c\,\Phi(I)$ for some $c>0$; equivalently, the range of $\Phi(I)$ is contained in the range of $Z$.

\vskip 5pt
\begin{defin}\label{defsemi} A positive linear map $\Phi:\bM_d\to\bM_d$ is called semi-contractive if $\Phi(Z)\le Z$ for some $Z\in\bP_{\Phi}$.
\end{defin}

\vskip 5pt
For instance, the map $\Psi$ of Lemma~\ref{lemblock} is semi-contractive. Indeed, $H$ and $K$ vanish on the kernel of $Z=q(A)\oplus q(B)$ and leave its range invariant, so that the range of $\Psi(I)=H^2+K^2$ is contained in that of $Z$, that is, $Z\in\bP_{\Psi}$.

We consider $\bM_d$ as a Hilbert space with the Hilbert--Schmidt inner product $\langle X,Y\rangle=\Tr X^*Y$. A linear map $\Phi:\bM_d\to\bM_d$ is self-adjoint if it is self-adjoint on this Hilbert space, that is, $\Tr \Phi(X)^*Y=\Tr X^*\Phi(Y)$ for all $X,Y\in\bM_d$. For instance, maps of the form $X\mapsto\sum_k H_kXH_k$ with Hermitian $H_k$, such as $\Psi$, are self-adjoint. We denote by $\|\Phi\|_{2\to 2}$ and $\|\Phi\|_{\infty\to\infty}$ the norms of $\Phi$ as an operator on $(\bM_d,\|\cdot\|_2)$ and on $(\bM_d,\|\cdot\|_\infty)$, respectively.

\vskip 5pt
\begin{lemma}\label{semi-HS} Let $\Phi:\bM_d\to\bM_d$ be a self-adjoint, semi-contractive positive linear map. Then
$$
\|\Phi\|_{2\to 2} \le 1.
$$
\end{lemma}

\vskip 5pt
\begin{proof} Let $Z\in\bP_{\Phi}$ be such that $\Phi(Z)\le Z$, and let $P$ be the support projection of $Z$. For $X\ge 0$, we have $0\le\Phi(X)\le\|X\|_\infty\Phi(I)\le c\|X\|_\infty Z$, so that the range of $\Phi(X)$ is contained in that of $Z$. By linearity, $\Phi$ takes its values in $P\bM_dP$. Since $\Phi$ is self-adjoint, it follows that $\Phi(X)=\Phi(PXP)$ for all $X\in\bM_d$: indeed, for every $Y\in\bM_d$,
$$
\Tr Y^*\Phi(X-PXP)=\Tr \Phi(Y)^*(X-PXP)=0,
$$
because $\Phi(Y)\in P\bM_dP$. Hence we may regard $\Phi$ as a self-adjoint, positive linear map on $P\bM_dP\equiv\bM_r$, where $r$ is the rank of $Z$, with the same norm $\|\cdot\|_{2\to 2}$; on this space, $Z$ is invertible. Thus we may assume that $Z$ is invertible.

For an invertible $T\in\bM_d$, denote by $m_T$ the congruence map $X\mapsto T^*XT$ on $\bM_d$, and consider the positive linear map
$$
\widetilde{\Phi}=m_{Z^{-1/2}}\circ \Phi \circ m_{Z^{1/2}},\qquad \widetilde{\Phi}(X)=Z^{-1/2}\Phi\left(Z^{1/2}XZ^{1/2}\right)Z^{-1/2}.
$$
Then $\widetilde{\Phi}(I)=Z^{-1/2}\Phi(Z)Z^{-1/2}\le I$. Since $\|\widetilde{\Phi}\|_{\infty\to\infty}=\|\widetilde{\Phi}(I)\|_\infty$ for a positive linear map, a consequence of the Russo--Dye theorem \cite[Chapter~2]{Bhatia}, we get $\|\widetilde{\Phi}\|_{\infty\to\infty}\le 1$. Hence the spectrum of $\widetilde{\Phi}$ lies in the closed unit disc. As $\Phi=m_{Z^{1/2}}\circ\widetilde{\Phi}\circ m_{Z^{-1/2}}$ is similar to $\widetilde{\Phi}$, the spectrum of $\Phi$ also lies in the closed unit disc. Since $\Phi$ is a self-adjoint operator on the Hilbert space $(\bM_d,\langle\cdot,\cdot\rangle)$, its norm is equal to its spectral radius, hence $\|\Phi\|_{2\to 2} \le 1$.
\end{proof}

\vskip 5pt
\begin{rem}\label{remRD} The Russo--Dye theorem used in the proof of Lemma~\ref{semi-HS} admits the following refinement \cite[Corollary~2.3]{BLRD}: if $\Phi:\bM_d\to\bM_n$ is a positive linear map and $Z\in\bM_d$ is a contraction, then there exists a unitary $U\in\bM_n$ such that
$$
|\Phi(Z)|\le \Phi(I)\# U\Phi(I)U^*\le \frac{\Phi(I)+U\Phi(I)U^*}{2}.
$$
Moreover, $U$ can be chosen so that it commutes with the support projection $Q$ of $\Phi(I)$. Indeed, as $\Phi(X)\le\|X\|_\infty\Phi(I)$ for $X\ge 0$, the map $\Phi$ takes its values in $Q\bM_nQ$; hence we may apply the above inequality to $\Phi$ regarded as a map from $\bM_d$ into $Q\bM_nQ\equiv\bM_r$, where $r$ is the rank of $Q$, and extend the resulting unitary of $Q\bM_nQ$ by the identity on the kernel of $Q$.
\end{rem}

\vskip 5pt
\begin{lemma}\label{semi-op} Let $\Phi:\bM_d\to\bM_d$ be a semi-contractive positive linear map of the form
$$
\Phi(X)= \sum_{k=1}^n H_kXH_k
$$
for some Hermitian matrices $H_1,\ldots,H_n\in\bM_d$. Then
$$
\|\Phi\|_{\infty \to \infty} \le \sqrt{n}.
$$
\end{lemma}

\vskip 5pt
\begin{proof}
Since $\|\Phi\|_{\infty\to\infty}=\|\Phi(I)\|_\infty$, there exists a unit vector $v\in\bC^d$ such that
\begin{align*}
\|\Phi\|_{\infty \to \infty} &=\langle v, \Phi(I)v\rangle = \sum_{k=1}^n \langle H_kv, H_kv\rangle \\
&=\Tr \sum_{k=1}^n |H_kv\rangle\langle H_kv| =\Tr \Phi(vv^*)=\| \Phi(vv^*)\|_1.
\end{align*}
Since $\Phi(vv^*)=\sum_{k=1}^n |H_kv\rangle\langle H_kv|$ has rank at most $n$, its trace norm is at most $\sqrt{n}$ times its Hilbert--Schmidt norm. As $\Phi$ is self-adjoint, Lemma~\ref{semi-HS} gives $\|\Phi(vv^*)\|_2\le\|vv^*\|_2=1$, and the proof is complete.
\end{proof}

\vskip 5pt
\begin{lemma}\label{semi-tr} Let $\Phi:\bM_d\to\bM_d$ be a semi-contractive positive linear map of the form
$$
\Phi(X)= \sum_{k=1}^n H_kXH_k
$$
for some Hermitian matrices $H_1,\ldots,H_n\in\bM_d$. Then
$$
\|\Phi\|_{1 \to 1} \le \sqrt{n},
$$
where $\|\Phi\|_{1\to 1}$ denotes the norm of $\Phi$ as an operator on $(\bM_d,\|\cdot\|_1)$.
\end{lemma}

\vskip 5pt
\begin{proof} Let $A\in\bM_d$. By the polar decomposition, there exists a unitary $U\in\bM_d$ such that $\|\Phi(A)\|_1=\Tr U^*\Phi(A)$. Since $\Phi$ is self-adjoint, and by Lemma~\ref{semi-op},
\[
\|\Phi(A)\|_1=\Tr \Phi(U)^*A\le\|\Phi(U)\|_\infty\|A\|_1\le\sqrt{n}\,\|A\|_1. \qedhere
\]
\end{proof}

\vskip 5pt
\begin{lemma}\label{semi-sym} Let $\Phi:\bM_d\to\bM_d$ be a semi-contractive positive linear map of the form
$$
\Phi(X)= \sum_{k=1}^n H_kXH_k
$$
for some Hermitian matrices $H_1,\ldots,H_n\in\bM_d$. Then, for every symmetric norm $\|\cdot\|$ on $\bM_d$ and every $X\in\bM_d$,
$$
\|\Phi(X)\| \le \sqrt{n}\,\|X\|.
$$
\end{lemma}

\vskip 5pt
\begin{proof} By the Fan dominance principle \cite[Theorem~IV.2.2]{BhatiaMA}, it suffices to prove the inequality for the Ky Fan $k$-norms $\|X\|_{(k)}=\sum_{j=1}^k s_j(X)$, $k=1,\ldots,d$, where $s_1(X)\ge\cdots\ge s_d(X)$ are the singular values of $X$. This follows from Lemmas~\ref{semi-op} and \ref{semi-tr} by a classical interpolation argument. Let $X=U\diag(s_1,\ldots,s_d)V^*$ be a singular value decomposition of $X$, with $s_j=s_j(X)$, and set
\begin{align*}
Y&=U\diag\big((s_1-s_k)_+,\ldots,(s_d-s_k)_+\big)V^*,\\
Z&=U\diag\big(\min\{s_1,s_k\},\ldots,\min\{s_d,s_k\}\big)V^*.
\end{align*}
Then $X=Y+Z$, $\|Y\|_1=\sum_{j=1}^k(s_j-s_k)$ and $\|Z\|_\infty=s_k$, so that $\|Y\|_1+k\|Z\|_\infty=\|X\|_{(k)}$. Since $\Phi(X)=\Phi(Y)+\Phi(Z)$, $\|\cdot\|_{(k)}\le\|\cdot\|_1$ and $\|\cdot\|_{(k)}\le k\|\cdot\|_\infty$, Lemmas~\ref{semi-op} and \ref{semi-tr} yield
\[
\|\Phi(X)\|_{(k)}\le \|\Phi(Y)\|_1+k\|\Phi(Z)\|_\infty\le\sqrt{n}\left(\|Y\|_1+k\|Z\|_\infty\right)=\sqrt{n}\,\|X\|_{(k)}. \qedhere
\]
\end{proof}

\section{Triangle inequalities for symmetric norms}\label{sec:sym}

We first consider the operator norm, which follows almost immediately from Section~\ref{sec:plm}.

\vskip 5pt
\begin{thm}\label{thmop} Let $\{A_k\}_{k=1}^m$ be in $\bM_d$. Then
$$
\left\|\left|\sum_{k=1}^m A_k\right|_{\qsym} \right\|_\infty\le 2^{1/4} \left\|\sum_{k=1}^m \left|A_k\right|_{\qsym}\right\|_\infty.
$$
\end{thm}

\vskip 5pt
\begin{proof} We use the notation of Section~\ref{sec:plm}, with $q(A)=|A|_{\qsym}$. By Lemma~\ref{lemblock} and Remark~\ref{remmulti},
$$
q^2\left(\sum_{k=1}^m A_k\right)=V^*\,\Psi(VV^*)\,V,
$$
where $V^*=\begin{bmatrix} q^{1/2}(A_1) & \cdots & q^{1/2}(A_m)\end{bmatrix}$ and $\Psi(X)=HXH+KXK$ on $\bM_{md}$, with $H$ and $K$ Hermitian and block diagonal. As observed after Definition~\ref{defsemi}, the map $\Psi$ is semi-contractive (the argument given there for two matrices works verbatim for $m$ matrices). Hence Lemma~\ref{semi-op}, with $n=2$, yields $\|\Psi\|_{\infty\to\infty}\le\sqrt{2}$. Therefore
\begin{align*}
\left\|q\left(\sum_{k=1}^m A_k\right)\right\|_\infty^2=\left\|q^2\left(\sum_{k=1}^m A_k\right)\right\|_\infty
&\le \|V\|_\infty^2\, \|\Psi(VV^*)\|_\infty \\
&\le \sqrt{2}\,\|V\|_\infty^2\, \|VV^*\|_\infty =\sqrt{2}\,\|V^*V\|_\infty^2,
\end{align*}
since $\|V\|_\infty^2=\|VV^*\|_\infty=\|V^*V\|_\infty$. As $V^*V=\sum_{k=1}^m q(A_k)$, taking square roots completes the proof.
\end{proof}

\vskip 5pt
Theorem~\ref{thmop} extends to all symmetric norms, with the same constant.

\vskip 5pt
\begin{thm}\label{thmsym} Let $\{A_k\}_{k=1}^m$ be in $\bM_d$. Then, for every symmetric norm $\|\cdot\|$ on $\bM_d$,
$$
\left\|\left|\sum_{k=1}^m A_k\right|_{\qsym} \right\|\le 2^{1/4} \left\|\sum_{k=1}^m \left|A_k\right|_{\qsym}\right\|.
$$
\end{thm}

\vskip 5pt
\begin{proof} By the Fan dominance principle \cite[Theorem~IV.2.2]{BhatiaMA}, it suffices to prove the inequality for the Ky Fan norms $\|\cdot\|_{(\ell)}$, $\ell=1,\ldots,d$. These norms are defined on $\bM_N$ for every $N\ge \ell$, which allows us to work in $\bM_{md}$. As in the proof of Theorem~\ref{thmop}, let $S=\sum_{k=1}^m A_k$, and let $V$ and $\Psi$ be given by Lemma~\ref{lemblock} and Remark~\ref{remmulti}, so that
$$
q(S)=\sqrt{V^*\Psi(VV^*)V}=\left|\Psi^{1/2}(VV^*)V\right|.
$$
Hence $\|q(S)\|_{(\ell)}=\sum_{j=1}^\ell s_j\big(\Psi^{1/2}(VV^*)V\big)$. By Horn's inequality (see \cite{BhatiaMA}, and \cite[Section~4]{BLtwo} for a simple proof avoiding antisymmetric tensor products), the singular values of a product $XY$ are log-majorized, hence weakly majorized, by the products $s_j(X)s_j(Y)$. Therefore, by the Cauchy--Schwarz inequality in $\bR^\ell$,
\begin{align*}
\|q(S)\|_{(\ell)}&\le\sum_{j=1}^\ell s_j^{1/2}\big(\Psi(VV^*)\big)\,s_j^{1/2}(V^*V) \\
&\le\left(\sum_{j=1}^\ell s_j\big(\Psi(VV^*)\big)\right)^{1/2}\left(\sum_{j=1}^\ell s_j(V^*V)\right)^{1/2}
=\left\|\Psi(VV^*)\right\|_{(\ell)}^{1/2}\,\|V^*V\|_{(\ell)}^{1/2}.
\end{align*}
By Lemma~\ref{semi-sym} with $n=2$, $\|\Psi(VV^*)\|_{(\ell)}\le\sqrt{2}\,\|VV^*\|_{(\ell)}=\sqrt{2}\,\|V^*V\|_{(\ell)}$, since $VV^*$ and $V^*V$ have the same nonzero eigenvalues. Hence
\[
\|q(S)\|_{(\ell)}\le 2^{1/4}\|V^*V\|_{(\ell)}=2^{1/4}\left\|\sum_{k=1}^mq(A_k)\right\|_{(\ell)}. \qedhere
\]
\end{proof}

\vskip 5pt
A variational proof of Theorem~\ref{thmsym}, which avoids Horn's inequality and works in infinite dimension, is given in Section~\ref{sec:inf}; see Theorem~\ref{thmKFinf}.

\vskip 5pt
The constant $2^{1/4}$ in Theorems~\ref{thmop} and \ref{thmsym} is optimal.

\vskip 5pt
\begin{prop}\label{propsharp} Let $d\ge 4$ and $m\ge 2$. Then there exist $A_1,\ldots,A_m\in\bM_d$ such that
$$
\left\|\left|\sum_{k=1}^m A_k\right|_{\qsym} \right\|_\infty= 2^{1/4} \left\|\sum_{k=1}^m \left|A_k\right|_{\qsym}\right\|_\infty.
$$
\end{prop}

\vskip 5pt
Before giving the proof, let us explain the idea of the example. We look for two matrices $A_+$ and $A_-$ whose real and imaginary parts are real symmetric matrices depending linearly on a unit vector $u_\pm=(a,\pm b)$ of $\bR^2$, $a,b>0$, $a^2+b^2=1$. Since $h$ and $k$ are linear, the components along the second coordinate cancel in $A_++A_-$, whereas those along the first coordinate add up. On the other hand, $q(A_+)+q(A_-)$ involves the projections onto $u_+$ and $u_-$, whose sum keeps some weight on the second coordinate. Moreover, letting the vector $u_\pm$ appear both in the real part and in the imaginary part of $A_\pm$ produces the factor $\sqrt{2}$ of Lemma~\ref{semi-op}. It then remains to optimize the parameter $a$.

\vskip 5pt
\begin{proof} Adding zero blocks and zero summands, we may assume that $d=4$ and $m=2$; indeed $|A\oplus 0|_{\qsym}=|A|_{\qsym}\oplus 0$. Let $0<a<1$, $b=\sqrt{1-a^2}$, and consider the real symmetric matrices
$$
H_\pm=\begin{bmatrix} 0&0&a&0\\ 0&0&\pm b&0\\ a&\pm b&0&0 \\ 0&0&0&0\end{bmatrix}, \qquad
K_\pm=\begin{bmatrix} 0&0&0&a\\ 0&0&0&\pm b\\ 0&0&0&0 \\ a&\pm b&0&0\end{bmatrix},
$$
and $A_\pm=H_\pm+iK_\pm$, so that $h(A_\pm)=H_\pm$ and $k(A_\pm)=K_\pm$. Let
$$
P_\pm=\begin{bmatrix} a^2&\pm ab\\ \pm ab&b^2\end{bmatrix}
$$
be the projection onto the line spanned by $(a,\pm b)$ in $\bR^2$. A direct computation gives
$$
H_\pm^2=P_\pm\oplus\begin{bmatrix} 1&0\\ 0&0\end{bmatrix},\qquad K_\pm^2=P_\pm\oplus\begin{bmatrix} 0&0\\ 0&1\end{bmatrix},
$$
hence $q^2(A_\pm)=2P_\pm\oplus I_2$ and $q(A_\pm)=\sqrt{2}\,P_\pm\oplus I_2$. Since $P_++P_-=\diag(2a^2,2b^2)$, we get
$$
q(A_+)+q(A_-)=\diag\left(2\sqrt{2}\,a^2,\ 2\sqrt{2}\,b^2,\ 2,\ 2\right).
$$
On the other hand, $h(A_++A_-)=H_++H_-$ and $k(A_++A_-)=K_++K_-$ are obtained from $H_+$ and $K_+$ by replacing $(a,b)$ with $(2a,0)$. The same computation then shows that $q^2(A_++A_-)=4a^2\diag(2,0,1,1)$, that is,
$$
q(A_++A_-)=\diag\left(2\sqrt{2}\,a,\ 0,\ 2a,\ 2a\right).
$$
Therefore
$$
\frac{\|q(A_++A_-)\|_\infty}{\|q(A_+)+q(A_-)\|_\infty}=\frac{2\sqrt{2}\,a}{\max\{2\sqrt{2}\,a^2,\,2\sqrt{2}\,b^2,\,2\}}.
$$
For $a^2\ge 1/2$, we have $b^2\le a^2$, and this ratio is equal to $\min\{\sqrt{2}\,a,\,1/a\}$, which is maximal when $\sqrt{2}\,a^2=1$. Taking $a=2^{-1/4}$, we have $2\sqrt{2}\,a^2=2$ and $2\sqrt{2}\,b^2=2\sqrt{2}-2<2$, so that the ratio is equal to $\sqrt{2}\,a=2^{1/4}$.
\end{proof}

\vskip 5pt
For $d\le 3$, the constant $2^{1/4}$ might be improved. For $d\ge 1$, let $c_d$ be the smallest constant such that
$$
\left\|\left|\sum_{k=1}^m A_k\right|_{\qsym} \right\|_\infty\le c_d \left\|\sum_{k=1}^m \left|A_k\right|_{\qsym}\right\|_\infty
$$
for all $m\ge 1$ and all $A_1,\ldots,A_m\in\bM_d$. Adding zero blocks shows that $c_1\le c_2\le c_3\le c_4=2^{1/4}$, and of course $c_1=1$. Numerical experiments give $c_2>1.06$ and $c_3>1.13$.

\vskip 5pt
\begin{ques}\label{quesd23} What are the best constants $c_2$ and $c_3$? Is $c_3<2^{1/4}$?
\end{ques}

\section{Infinite dimension}\label{sec:inf}

In this section, $\mathcal{H}$ is an arbitrary Hilbert space, not necessarily separable, and we keep the notation of Section~\ref{sec:plm}: for $A\in B(\mathcal{H})$, $A=h(A)+ik(A)$ is the Cartesian decomposition of $A$ and $q(A)=|A|_{\qsym}$. We show that Theorem~\ref{thmop} holds in $B(\mathcal{H})$. An approximation argument by compressions, as in the second proof of Theorem~\ref{thmBH}, does not seem to work here: the operator norm is only lower semicontinuous for the strong operator topology, which is enough for the left-hand side of the inequality, but not for the right-hand side. Instead, we adapt the proof of Theorem~\ref{thmop}. We need dimension free versions of Lemmas~\ref{semi-HS} and \ref{semi-op} for maps of the form $X\mapsto\sum_kH_kXH_k$. As in Section~\ref{sec:HS}, $\trS_2$ denotes the Hilbert space of Hilbert--Schmidt operators on $\mathcal{H}$, with the inner product $\langle X,Y\rangle=\Tr X^*Y$.

\vskip 5pt
\begin{lemma}\label{lemKraus} Let $W_1,\ldots,W_n\in B(\mathcal{H})$ and let $\Phi(X)=\sum_{j=1}^n W_jXW_j^*$. Then $\Phi$ maps $\trS_2$ into itself, and
$$
\|\Phi\|_{2\to 2}\le \left\|\sum_{j=1}^n W_jW_j^*\right\|_\infty^{1/2}\left\|\sum_{j=1}^n W_j^*W_j\right\|_\infty^{1/2}.
$$
\end{lemma}

\begin{proof} Let $X,Y\in\trS_2$. By the Cauchy--Schwarz inequality, first in $\trS_2$, then in $\bC^n$,
\begin{align*}
\left|\Tr Y^*\Phi(X)\right| &= \left|\sum_{j=1}^n \Tr (W_j^*Y)^*(XW_j^*)\right| \le \left(\sum_{j=1}^n \|W_j^*Y\|_2^2\right)^{1/2}\left(\sum_{j=1}^n \|XW_j^*\|_2^2\right)^{1/2} \\
&=\left(\Tr Y^*\Big(\sum_{j=1}^n W_jW_j^*\Big)Y\right)^{1/2}\left(\Tr X\Big(\sum_{j=1}^n W_j^*W_j\Big)X^*\right)^{1/2} \\
&\le \|Y\|_2\,\|X\|_2\,\left\|\sum_{j=1}^n W_jW_j^*\right\|_\infty^{1/2}\left\|\sum_{j=1}^n W_j^*W_j\right\|_\infty^{1/2}. \qedhere
\end{align*}
\end{proof}

\vskip 5pt
\begin{lemma}\label{leminf} Let $H_1,\ldots,H_n\in B(\mathcal{H})$ be Hermitian and let $\Psi(X)=\sum_{k=1}^n H_kXH_k$. Assume that $\Psi(Z)\le Z$ for some positive invertible $Z\in B(\mathcal{H})$. Then $\|\Psi\|_{2\to 2}\le 1$ and
$$
\|\Psi(I)\|_\infty\le\sqrt{n}.
$$
\end{lemma}

\begin{proof} As in the proof of Lemma~\ref{semi-HS}, for an invertible $T\in B(\mathcal{H})$, denote by $m_T$ the congruence map $X\mapsto T^*XT$ on $B(\mathcal{H})$, and consider the positive linear map
$$
\widetilde{\Psi}=m_{Z^{-1/2}}\circ \Psi \circ m_{Z^{1/2}},\qquad \widetilde{\Psi}(X)=Z^{-1/2}\Psi\left(Z^{1/2}XZ^{1/2}\right)Z^{-1/2}.
$$
Then $\widetilde{\Psi}(I)=Z^{-1/2}\Psi(Z)Z^{-1/2}\le I$, and since $\widetilde{\Psi}$ is positive, $\widetilde{\Psi}^{j+1}(I)=\widetilde{\Psi}^{j}(\widetilde{\Psi}(I))\le\widetilde{\Psi}^{j}(I)$, so that $\widetilde{\Psi}^j(I)\le I$ for all $j\ge 1$. As $\Psi^j=m_{Z^{1/2}}\circ\widetilde{\Psi}^j\circ m_{Z^{-1/2}}$, this means that $\Psi^j(Z)=Z^{1/2}\widetilde{\Psi}^j(I)Z^{1/2}\le Z$. Since $I\le\|Z^{-1}\|_\infty Z$, we obtain
$$
\Psi^j(I)\le \|Z^{-1}\|_\infty\Psi^j(Z)\le \|Z^{-1}\|_\infty Z, \qquad j\ge 1.
$$
In finite dimension, the bound $\|\widetilde{\Psi}\|_{\infty\to\infty}\le 1$ would directly show that the spectrum of $\Psi$ lies in the closed unit disc, as in the proof of Lemma~\ref{semi-HS}. In infinite dimension, the spectra of $\Psi$ as an operator on $B(\mathcal{H})$ and on $\trS_2$ may differ, and we transfer the above bound to $\trS_2$ by Lemma~\ref{lemKraus}. The map $\Psi^j$ is of the form $X\mapsto\sum_w W_wXW_w^*$, where $W_w=H_{k_1}\cdots H_{k_j}$ runs over all words of length $j$ in $H_1,\ldots,H_n$. Since $W_w^*$ is the reversed word, $\sum_wW_w^*W_w=\sum_wW_wW_w^*=\Psi^j(I)$. Hence Lemma~\ref{lemKraus} yields
$$
\|\Psi^j\|_{2\to 2}\le\|\Psi^j(I)\|_\infty\le\|Z^{-1}\|_\infty\|Z\|_\infty, \qquad j\ge 1,
$$
so that the spectral radius of $\Psi$, as an operator on $\trS_2$, is at most $1$. Since $\Psi$ is self-adjoint on the Hilbert space $\trS_2$, its norm is equal to its spectral radius, thus $\|\Psi\|_{2\to 2}\le 1$.

Now, for every unit vector $v\in\mathcal{H}$,
$$
\langle v,\Psi(I)v\rangle=\sum_{k=1}^n\|H_kv\|^2=\Tr \Psi(vv^*)=\|\Psi(vv^*)\|_1.
$$
Since $\Psi(vv^*)=\sum_{k=1}^n|H_kv\rangle\langle H_kv|$ has rank at most $n$, we get
$$
\|\Psi(vv^*)\|_1\le\sqrt{n}\,\|\Psi(vv^*)\|_2\le\sqrt{n}\,\|vv^*\|_2=\sqrt{n}.
$$ Hence $\|\Psi(I)\|_\infty\le\sqrt{n}$.
\end{proof}

\vskip 5pt
\begin{rem}\label{remapprox} One might try to avoid Lemma~\ref{lemKraus} as follows. Since $\Psi$ is self-adjoint on $\trS_2$, every point $x$ of its spectrum as an operator on $\trS_2$ is an approximate eigenvalue: there exist $u_\ell\in\trS_2$ with $\|u_\ell\|_2=1$ and $\|\Psi(u_\ell)-xu_\ell\|_2\to 0$, hence also $\|\Psi(u_\ell)-xu_\ell\|_\infty\to 0$. However, this does not show that $x$ belongs to the spectrum of $\Psi$ as an operator on $B(\mathcal{H})$, because $\|u_\ell\|_\infty$ may tend to $0$. For instance, if $P_\ell$ is a projection of rank $\ell$ and $u_\ell=\ell^{-1/2}P_\ell$, then $\|u_\ell\|_2=1$ and
$$
\|\Psi(u_\ell)-xu_\ell\|_\infty\le\left(\|\Psi\|_{\infty\to\infty}+|x|\right)\ell^{-1/2}\longrightarrow 0
$$
for every $x\in\bC$. This difficulty does not occur in finite dimension, since $\|u\|_\infty\ge d^{-1/2}\|u\|_2$ for $u\in\bM_d$.
\end{rem}

\vskip 5pt
In finite dimension, Lemma~\ref{leminf} gives another proof of Lemma~\ref{semi-op} for maps with an invertible witness $Z$, which avoids the Russo--Dye theorem. We are now in a position to state the main result of this section, in the stronger form of an operator inequality.

\vskip 5pt
\begin{thm}\label{thminf} Let $\{A_k\}_{k=1}^m$ be in $B(\mathcal{H})$ and set $T=\sum_{k=1}^m|A_k|_{\qsym}$. Then
$$
\left|\sum_{k=1}^m A_k\right|_{\qsym}^2\le\sqrt{2}\,\|T\|_\infty\, T.
$$
In particular,
$$
\left\|\left|\sum_{k=1}^m A_k\right|_{\qsym} \right\|_\infty\le 2^{1/4} \left\|\sum_{k=1}^m \left|A_k\right|_{\qsym}\right\|_\infty.
$$
\end{thm}

\begin{proof} Let $S=\sum_{k=1}^m A_k$ and $\varepsilon>0$. Set $Q_k=\left(q^2(A_k)+\varepsilon^2I\right)^{1/2}$. Then $Q_k$ is invertible, $q(A_k)\le Q_k$, and $\|Q_k-q(A_k)\|_\infty\le\varepsilon$. On $\mathcal{H}^m=\mathcal{H}\oplus\cdots\oplus\mathcal{H}$, consider
$$
H=\bigoplus_{k=1}^m Q_k^{-1/2}h(A_k)Q_k^{-1/2},\qquad K=\bigoplus_{k=1}^m Q_k^{-1/2}k(A_k)Q_k^{-1/2},\qquad Z=\bigoplus_{k=1}^m Q_k,
$$
the map $\Psi(X)=HXH+KXK$ on $B(\mathcal{H}^m)$, and the operator $V:\mathcal{H}\to\mathcal{H}^m$ given by $V^*=\begin{bmatrix} Q_1^{1/2} & \cdots & Q_m^{1/2}\end{bmatrix}$. Exactly as in the proof of Lemma~\ref{lemblock}, and even more simply since the operators $Q_k$ are invertible, we have
$$
V^*HVV^*HV=\sum_{j,l=1}^m h(A_j)h(A_l)=h^2(S), \qquad V^*KVV^*KV=k^2(S),
$$
so that $q^2(S)=V^*\Psi(VV^*)V$. Furthermore,
$$
\Psi(Z)=\bigoplus_{k=1}^m Q_k^{-1/2}\left(h^2(A_k)+k^2(A_k)\right)Q_k^{-1/2}=\bigoplus_{k=1}^m Q_k^{-1/2}q^2(A_k)Q_k^{-1/2}\le Z.
$$
Thus Lemma~\ref{leminf}, with $n=2$, yields $\Psi(I)\le\sqrt{2}\,I$. Since $\Psi$ is positive, $\Psi(VV^*)\le\|VV^*\|_\infty\Psi(I)$, hence
$$
q^2(S)=V^*\Psi(VV^*)V\le\|VV^*\|_\infty V^*\Psi(I)V\le\sqrt{2}\,\|V^*V\|_\infty V^*V=\sqrt{2}\,\|T_\varepsilon\|_\infty T_\varepsilon,
$$
where $T_\varepsilon=\sum_{k=1}^mQ_k$. Letting $\varepsilon\to 0$, we have $T_\varepsilon\to T$ in norm, which proves the operator inequality. The norm inequality follows by taking norms and square roots.
\end{proof}

\vskip 5pt
When $T$ is compact, $\sum_kA_k$ is easily seen to be compact, as each $A_k$ is, and by the minimax principle the operator inequality of Theorem~\ref{thminf} yields, for all $j$,
$$
\lambda_j^2\Big(\Big|\sum_{k=1}^m A_k\Big|_{\qsym}\Big)\le\sqrt{2}\,\|T\|_\infty\,\lambda_j(T).
$$

\vskip 5pt
\begin{rem} The regularization used in the proof of Theorem~\ref{thminf} also works in finite dimension. It provides a proof of Theorem~\ref{thmop} which avoids generalized inverses and the reduction to the support of $Z$, and it shows that Theorem~\ref{thmop} holds in the stronger form of the operator inequality of Theorem~\ref{thminf}.
\end{rem}

\vskip 5pt
We now extend Theorem~\ref{thmsym} to $B(\mathcal{H})$. For $X\in B(\mathcal{H})$ and $\ell\ge 1$, we set
$$
\|X\|_{(\ell)}=\sup\left\{\left|\Tr CX\right| : C\in B(\mathcal{H}),\ \rank C\le\ell,\ \|C\|_\infty\le 1\right\}.
$$
This is a norm on $B(\mathcal{H})$, and it is well known that $\|X\|_{(\ell)}$ is the sum of the $\ell$ largest $s$-numbers of $X$; thus $\|\cdot\|_{(\ell)}$ is the Ky Fan $\ell$-norm. We shall only use the above definition. Note that $\|X\|_{(\ell)}\le\ell\|X\|_\infty$, since $\|C\|_1\le\ell$ for $C$ as above.

\vskip 5pt
\begin{lemma}\label{lemKFinf} Let $H_1,\ldots,H_n\in B(\mathcal{H})$ be Hermitian and let $\Psi(X)=\sum_{k=1}^n H_kXH_k$. Assume that $\Psi(Z)\le Z$ for some positive invertible $Z\in B(\mathcal{H})$. Then, for all $X\in B(\mathcal{H})$ and $\ell\ge 1$,
$$
\|\Psi(X)\|_{(\ell)}\le\sqrt{n}\,\|X\|_{(\ell)}.
$$
\end{lemma}

\begin{proof} By Lemma~\ref{leminf}, $\|\Psi(I)\|_\infty\le\sqrt{n}$. Hence, for all $Y\in B(\mathcal{H})$, $\|\Psi(Y)\|_\infty\le\sqrt{n}\,\|Y\|_\infty$; indeed, for $x,y\in\mathcal{H}$,
$$
\left|\langle x,\Psi(Y)y\rangle\right|\le\|Y\|_\infty\sum_{k=1}^n\|H_kx\|\,\|H_ky\|\le \|Y\|_\infty\langle x,\Psi(I)x\rangle^{1/2}\langle y,\Psi(I)y\rangle^{1/2}.
$$
Similarly, for every trace class operator $A$, $\|\Psi(A)\|_1\le\sqrt{n}\,\|A\|_1$: writing $\|\Psi(A)\|_1=\Tr U^*\Psi(A)$ for a partial isometry $U$, we have $\Tr U^*\Psi(A)=\Tr\Psi(U^*)A$, which is at most $\|\Psi(U^*)\|_\infty\|A\|_1$.

Now let $C\in B(\mathcal{H})$ with $\rank C\le\ell$ and $\|C\|_\infty\le 1$. Then $\Tr C\Psi(X)=\Tr \Psi(C)X$, and $D=n^{-1/2}\Psi(C)$ is a finite rank operator with $\|D\|_\infty\le 1$ and $\|D\|_1\le\|C\|_1\le\ell$. Write $D=\sum_{i=1}^N d_i\,|x_i\rangle\langle y_i|$ with orthonormal systems $\{x_i\}$, $\{y_i\}$ and singular values $d_i\in[0,1]$ such that $\sum_i d_i\le\ell$. The extreme points of the polytope $\{t\in[0,1]^N:\sum_it_i\le\ell\}$ are the $0$--$1$ vectors with at most $\ell$ nonzero entries (if a point of the polytope has a coordinate in $(0,1)$, then either it has another one, or $\sum_it_i<\ell$; in both cases, it is the midpoint of two distinct points of the polytope). Hence $D$ is a convex combination of operators of the form $\sum_{i\in I}|x_i\rangle\langle y_i|$ with $|I|\le\ell$, which are contractions of rank at most $\ell$. Therefore $|\Tr DX|\le\|X\|_{(\ell)}$, that is, $|\Tr C\Psi(X)|\le\sqrt{n}\,\|X\|_{(\ell)}$. Taking the supremum over $C$ completes the proof.
\end{proof}

\vskip 5pt
\begin{thm}\label{thmKFinf} Let $\{A_k\}_{k=1}^m$ be in $B(\mathcal{H})$. Then, for all $\ell\ge 1$,
$$
\left\|\left|\sum_{k=1}^m A_k\right|_{\qsym} \right\|_{(\ell)}\le 2^{1/4} \left\|\sum_{k=1}^m \left|A_k\right|_{\qsym}\right\|_{(\ell)}.
$$
\end{thm}

\begin{proof} Let $S=\sum_{k=1}^mA_k$, $T=\sum_{k=1}^m q(A_k)$, $\varepsilon>0$, and let $Q_k$, $V$, $\Psi$ be as in the proof of Theorem~\ref{thminf}, so that $q^2(S)=V^*\Psi(W)V$ with $W=VV^*$, and $\Psi$ satisfies the assumptions of Lemma~\ref{lemKFinf} with $n=2$. Set $G=\Psi^{1/2}(W)V$, so that $q(S)=|G|$, and let $G=J|G|$ be the polar decomposition of $G$, so that $q(S)=J^*G$.

Let $C\in B(\mathcal{H})$ with $\rank C\le\ell$ and $\|C\|_\infty\le 1$. Then $C'=CJ^*$ is a contraction of rank at most $\ell$ from $\mathcal{H}^m$ to $\mathcal{H}$. Let $P$ be the projection of $\mathcal{H}^m$ onto the orthocomplement of the kernel of $C'$, so that $C'=C'P$ and $\rank P\le \ell$. By the Cauchy--Schwarz inequality in $\trS_2$,
\begin{align*}
\left|\Tr Cq(S)\right|&=\left|\Tr C'G\right|=\left|\Tr \left(P\Psi^{1/2}(W)\right)\left(VC'\right)\right| \\
&\le \left(\Tr P\Psi(W)\right)^{1/2}\left(\Tr C'C'^*\,V^*V\right)^{1/2}\le \|\Psi(W)\|_{(\ell)}^{1/2}\,\|V^*V\|_{(\ell)}^{1/2},
\end{align*}
since $P$ and $C'C'^*$ are contractions of rank at most $\ell$. By Lemma~\ref{lemKFinf}, $\|\Psi(W)\|_{(\ell)}\le\sqrt{2}\,\|W\|_{(\ell)}$. Moreover, if $V=U|V|$ is the polar decomposition of $V$, then $W=U(V^*V)U^*$, so that $\Tr CW=\Tr(U^*CU)V^*V$ for every $C$; hence $\|W\|_{(\ell)}\le\|V^*V\|_{(\ell)}$. Taking the supremum over $C$, we obtain
$$
\|q(S)\|_{(\ell)}\le 2^{1/4}\|V^*V\|_{(\ell)}=2^{1/4}\Big\|\sum_{k=1}^m Q_k\Big\|_{(\ell)}.
$$
Since $\|\sum_kQ_k-T\|_{(\ell)}\le\ell\,\|\sum_kQ_k-T\|_\infty\le\ell m\varepsilon$, letting $\varepsilon\to 0$ completes the proof.
\end{proof}

\vskip 5pt
\begin{rem}\label{remKF} Since $\|\cdot\|_{(\ell)}$ is the sum of the $\ell$ largest $s$-numbers, Theorem~\ref{thmKFinf} is a weak majorization: the sequence of $s$-numbers of $|\sum_kA_k|_{\qsym}$ is weakly majorized by $2^{1/4}$ times the sequence of $s$-numbers of $\sum_k|A_k|_{\qsym}$. Consequently, the inequality of Theorem~\ref{thmsym} holds for every fully symmetric norm, for instance for the Schatten $p$-norms, $1\le p\le\infty$. Furthermore, since $\lim_{\ell\to\infty}\ell^{-1}\|X\|_{(\ell)}=\|X\|_{\mathrm{ess}}$ is the essential norm of $X$, Theorem~\ref{thmKFinf} also yields
$$
\left\|\left|\sum_{k=1}^m A_k\right|_{\qsym} \right\|_{\mathrm{ess}}\le 2^{1/4} \left\|\sum_{k=1}^m \left|A_k\right|_{\qsym}\right\|_{\mathrm{ess}}.
$$
\end{rem}

\section*{Declaration of generative AI and AI-assisted technologies in the manuscript preparation process}

During the preparation of this work, the authors defined the scope of the study, formulated the mathematical problems and initiated the research. The AI assistants Claude (Anthropic) and ChatGPT (OpenAI) were used to carry out numerical experiments, to assist with some of the proofs, and to improve the presentation of the text. Both authors reviewed the final version of the manuscript, checked its mathematical content, and take full responsibility for the content of the publication.

\end{document}